\documentclass[11pt]{amsart}

\usepackage[T1]{fontenc}
\usepackage{amsfonts,amsmath,amssymb,amsthm,microtype}
\usepackage{xcolor,hyperref}
\hypersetup{
  colorlinks=true,
  linktoc=all,
  linkcolor=blue,
  citecolor=blue,
  urlcolor=blue,
  pdftitle={An elementary proof of Ko\l odziej's L-infinity-estimate},
  pdfauthor={Bin Guo, Jian Song and Jacob Sturm}
}

\DeclareMathOperator{\tr}{tr}
\newcommand{\omegaphi}{\omega_{\varphi}}
\newcommand{\omegapsi}{\omega_{\psi}}
\newcommand{\ddc}{i\partial\bar\partial}
\newcommand{\PSH}{\mathrm{PSH}}
\newcommand{\cH}{\mathcal{H}}
\newcommand{\cP}{\mathcal{P}}

\newtheorem{theorem}{Theorem}[section]
\newtheorem{lemma}{Lemma}[section]
\newtheorem{corollary}{Corollary}[section]
\theoremstyle{remark}
\newtheorem*{remark}{Remark}
\numberwithin{equation}{section}
\allowdisplaybreaks[1]

\title[Ko\l odziej's $L^\infty$-estimate]
  {An elementary proof of Ko\l odziej's $L^\infty$-estimate}
\author[Bin Guo, Jian Song and Jacob Sturm]{Bin Guo $^*$, Jian Song $^\dagger$ and Jacob Sturm $^{\dagger\dagger}$}
\address{$^*$ Department of Mathematics \& Computer Science, Rutgers University, Newark, NJ 07102}
\email{bguo@rutgers.edu}
\address{$^\dagger$ Department of Mathematics, Rutgers University, Piscataway, NJ 08854}
\email{jiansong@math.rutgers.edu}
\address{$^{\dagger\dagger}$ Department of Mathematics \& Computer Science, Rutgers University, Newark, NJ 07102}
\email{sturm@newark.rutgers.edu}
\thanks{Research supported in part by the National Science Foundation under grants
DMS-2303508 and DMS-2505575.}
\date{}

\begin{document}
\raggedbottom

\begin{abstract}
Ko\l odziej's $L^\infty$-estimate for the complex Monge-Amp\`ere equation
is one of the fundamental theorems in complex analysis and geometry. We give a short and elementary proof of this estimate, based on the
heat flow of the linearized equation.
\end{abstract}
\maketitle

\section{Introduction}

Let $(X,\omega)$ be a compact K\"ahler manifold of $\dim_{\mathcal{C}} X =n\geq 2$ equipped with a smooth K\"ahler metric $\omega$. We assume $\omega^n$ is a probability measure after normalization, i.e. $\int_X\omega^n=1$. For $u\in \PSH(X, \omega)$, we write $\omega_u=\omega+\ddc u$. Let $\mu=f\omega^n$
be a probability measure on $X$ for some nonnegative $f\in L^1(X, \omega^n)$. We consider the following complex Monge-Amp\`ere
equation
\begin{equation}\label{eq:ma}
 \omegaphi^n=\mu,\qquad
 \varphi\in\PSH(X,\omega),\qquad \sup_X\varphi=0.
\end{equation}

In his solution of the Calabi conjecture, Yau~\cite{Yau} proved that
\eqref{eq:ma} admits a unique smooth solution when $f$ is smooth and
strictly positive. A key step in his proof was an a priori
$L^\infty$-estimate for $\varphi$. A fundamental advance was then made by
Ko\l odziej~\cite{Kolodziej98}, who showed by methods of pluripotential
theory that a bound on $\|f\|_{L^p(X,\omega^n)}$ for some $p>1$ already
suffices.

More recently, Guo, Phong and Tong~\cite{GPT} gave a PDE proof of
Ko\l odziej's estimate, using solutions of auxiliary
Monge-Amp\`ere equations. In the present note, we also make use of an
auxiliary Monge-Amp\`ere equation, but for a different purpose.  It serves as test functions
to estimate a time average of the heat kernel of the linearized equation at a minimum point of $\varphi$. The choice of the base point is motivated by the heat kernel argument of Jian and Song~\cite{Jian-Song}
for the K\"ahler-Ricci flow. As shown in \cite{GPSS, Jian-Song}, estimates
for the linearized equation are an extremely powerful tool in the study of
nonlinear geometric PDEs, in both the elliptic and the parabolic settings.

We would only need a bound
for the $L^{2n}(\mu)$ norms of normalized K\"ahler potentials. More precisely, we set
\[
 \cH_\omega=\left\{u\in C^\infty(X,\mathbb{R})\cap\PSH(X,\omega)
             : \sup_X u=0\right\},\qquad
 \mathcal{A}(\mu)=\sup_{u\in\cH_\omega}\|u\|_{L^{2n}(\mu)}.
\]

The functional $\mathcal{A}(\mu)$ can
be viewed as a $2n$-moment analogue of the pluricomplex energy of the measure $\mu$.  Our main result is the following theorem.

\begin{theorem}\label{thm:main}
Assume that $\mathcal{A}(\mu)<\infty$. Then the equation \eqref{eq:ma} has
a unique solution $\varphi\in L^\infty(X)\cap\PSH(X,\omega)$ satisfying the following uniform $L^\infty$-estimate
\[
 \|\varphi\|_{L^\infty(X)}\leq 26\,\mathcal{A}(\mu).
\]
\end{theorem}

$\mathcal{A}(\mu)$ is always finite if $f\in C^\infty(X)$ by Tian's $\alpha$-invariant.  The heat flow method used in the proof of Theorem~\ref{thm:main} has a
wide range of applications. For instance, two solutions can be compared
by centering the heat kernel at a minimum point of their difference, and
the resulting stability estimates yield the continuity of solutions by
approximation. Moreover, a uniform bound for $\mathcal{A}(\mu)$ will yield quantitative $L^\infty$ estimates, sharp stability estimates and uniform heat kernel estimates. Such results can be readily achieved and will be discussed in separate notes. 

We now explain how Theorem~\ref{thm:main} implies Ko\l odziej's estimate.
 Let $\alpha(X,[\omega])$ be Tian's
$\alpha$-invariant~\cite{Tian} and we fix  $0<\alpha<\alpha(X,[\omega])$. By its definition, there is a constant
$C_\alpha$ such that
\begin{equation}\label{eq:alpha}
 \int_X e^{-\alpha u}\omega^n\leq C_\alpha
 \qquad\text{for all }u\in\cH_\omega.
\end{equation}

\pagebreak[3]
As a direct application of Theorem~\ref{thm:main}, we obtain
Ko\l odziej's $L^\infty$-estimate in the following explicit form.

\begin{corollary}\label{cor:lp}
Let $f\in L^p(X,\omega^n)$ for some $1<p<\infty$ and  
$p^*=p/(p-1)$. Then the normalized solution of
\eqref{eq:ma} satisfies the following $L^\infty$-estimate
\begin{equation}\label{eq:lp}
 \|\varphi\|_{L^\infty(X)}
 \leq \frac{26}{\alpha}
 \left(\log C_\alpha+p^*\log\|f\|_{L^p(X,\omega^n)}+2np^*\right).
\end{equation}
\end{corollary}

The proofs of Theorem~\ref{thm:main} and Corollary~\ref{cor:lp} are elementary, avoiding pluripotential theory, the maximum principle, and any sophisticated techniques from the theory of PDEs. One should be able to apply our method of averaging the heat kernel to a wide range of nonlinear complex PDEs. The $\log$-linear dependence should be optimal, however the coefficient $26\alpha^{-1} p^*\log C_\alpha$ can be certainly improved.

\begin{remark} The same method easily applies to big classes. Suppose that $\omega$ is big and semi-positive, with $\int_X\omega^n=1$. Then the estimates of Theorem~\ref{thm:main} and
Corollary~\ref{cor:lp} still hold. This recovers the $L^\infty$-estimates
of Eyssidieux-Guedj-Zeriahi~\cite{EGZ}
and Zhou Zhang~\cite{Zhang}. It also extends to the collapsing family case studied by Demailly-Pali~\cite{DP}. 

 More generally, suppose that the class $[\omega]$ is big and $\omega$ is a smooth closed $(1,1)$-form, and write $\mu=f\nu$,
where $\nu$ is a probability measure with a smooth, possibly vanishing, density. If we let $V_\omega=\sup\{u\in\PSH(X,\omega):u\leq0\}$ be the envelope of $[\omega]$, then the normalized
solution of $\langle\omegaphi^n\rangle=\operatorname{vol}([\omega])\,\mu$
satisfies
\begin{equation}\label{eq:big}
 \|\varphi-V_\omega\|_{L^\infty(X)}
 \leq 26 \sup_u\|V_\omega-u\|_{L^{2n}(\mu)}\leq\frac{26}{\alpha}
 \left(\log C_\alpha+p^*\log\|f\|_{L^p(\nu)}+2np^*\right),
\end{equation}
where $ C_\alpha=\sup_u\int_X e^{\alpha(V_\omega-u)}\,d\nu$
and both suprema are taken over $u\in\PSH(X,\omega)$ with $\sup_Xu=0$.
The second inequality in \eqref{eq:big} requires that $f\in L^p(\nu)$ for
some $1<p<\infty$, and that $C_\alpha<\infty$ for some $\alpha>0$. This recovers the estimates in \cite {BEGZ}.
\end{remark}

\bigskip

\section{The heat kernel estimate}\label{sec:heat}

Throughout this section, we assume that $f$ is smooth and $f>0$.
By Yau's theorem~\cite{Yau}, the solution $\varphi$ of \eqref{eq:ma} is then
smooth with $\omegaphi>0$. We set
\[
 M=\|\varphi\|_{L^\infty(X)}=-\min_X\varphi,\qquad
 \Delta_\varphi u=\tr_{\omegaphi}(\ddc u),\qquad
 P_t=e^{t\Delta_\varphi}.
\]
 Here $\Delta_\varphi$ is the Laplace operator associated with $\omega_\varphi$, and its heat operator 
$P_t$ preserves positivity and constants. We fix, once and for all, a point
$x_0\in X$ where $\varphi$ attains its minimum, i.e. $\varphi(x_0)=-M$.
Our starting point is the following simple observation.

\begin{lemma}\label{lem:minimum}
For all $t>0$,
\begin{equation}\label{eq:drift}
 M\leq nt+P_t(-\varphi)(x_0).
\end{equation}
\end{lemma}

\begin{proof}
Since $\Delta_\varphi\varphi=n-\tr_{\omegaphi}\omega\leq n$, we have
\[
 M-P_t(-\varphi)(x_0)=P_t\varphi(x_0)-\varphi(x_0)
 =\int_0^t P_s(\Delta_\varphi\varphi)(x_0)\,ds\leq nt.\qedhere
\]
\end{proof}

The key ingredient of our method is to average the heat operators in time.
For $T>0$, we set
\begin{equation}\label{eq:average}
 \cP_T u(x)=3\int_0^1 s^2 P_{(1+s)T/2}u(x)\,ds,\qquad
 B_T(x)=\sup_{\substack{h\in C^\infty(X),\ h>0\\
                       \|h\|_{L^n(\mu)}=1}}\cP_T h(x).
\end{equation}

The operator $\cP_T$ is the average of the heat operators $P_t$ over
$t\in[T/2,T]$. It is in fact a probability measure in space-time. The weight can be viewed as a cut-off function in time, and the choice of the weight is not canonical. Since the heat kernel is smooth and bounded for $t\geq T/2$, we have $B_T(x)<\infty$.
By positivity and approximation, it follows that
\begin{equation}\label{eq:duality}
 |\cP_T u(x)|\leq B_T(x)\|u\|_{L^n(\mu)},\qquad u\in C(X).
\end{equation}

\begin{corollary}\label{cor:minimum}
For every $T>0$,
\[
 M\leq nT+B_T(x_0)\,\mathcal{A}(\mu).
\]
\end{corollary}

\begin{proof}
We average \eqref{eq:drift}, with $t=(1+s)T/2\leq T$, against the
probability measure $3s^2\,ds$ on $[0,1]$. In view of \eqref{eq:duality},
this gives
\[
 M\leq nT+\cP_T(-\varphi)(x_0)
 \leq nT+B_T(x_0)\|\varphi\|_{L^n(\mu)}
 \leq nT+B_T(x_0)\mathcal{A}(\mu),
\]
where the last inequality holds since $\mu(X)=1$ and $\varphi\in\cH_\omega$.
\end{proof}

Thus the proof of Theorem~\ref{thm:main} reduces to a bound for
$B_T(x_0)$. This is provided by the next lemma, exactly where the
auxiliary Monge-Amp\`ere equation enters.

\begin{lemma}\label{lem:average}
For all $T>0$,
\begin{equation}\label{eq:closure}
 B_T(x_0)\leq 6+\frac{4\sqrt{3}\,\mathcal{A}(\mu)}{nT}B_T(x_0)^{1/2}.
\end{equation}
In particular, $B_T(x_0)\leq24$ whenever $nT\geq2\mathcal{A}(\mu)$.
\end{lemma}

\begin{proof}
Let $h\in C^\infty(X)$ satisfy $h>0$ and $\|h\|_{L^n(\mu)}=1$ as in the constraint for the definition of $B_T(x)$ in \eqref{eq:average}. Since $h^n\mu$ is a probability
measure, Yau's theorem gives a unique solution $\psi\in\cH_\omega$ solving
$\omegapsi^n=h^n\omegaphi^n$ with $\sup_X \psi =0$. By the arithmetic-geometric mean inequality,
\begin{equation}\label{eq:trace}
 nh= \left( \omega_\psi^n/ \omegaphi^n\right)^{1/n} \leq\tr_{\omegaphi}\omegapsi
=\tr_{\omegaphi}\omega+\Delta_\varphi\psi.
\end{equation}
We estimate the contributions of the two terms on the right-hand side
separately. For the first term, we have
\[\cP_T u = \frac{6}{T} \int_{T/2}^T \left(\frac{2t}{T} -1\right)^2 P_t u \, dt  \leq \frac{6}{T}\int_{0}^T P_t u \, dt\]
for all $u \geq 0$ and so 
\begin{align*}
 \cP_T(\tr_{\omegaphi}\omega)(x_0)
 &\leq\frac{6}{T}\int_0^T P_t(n-\Delta_\varphi\varphi)(x_0)\,dt
 =6n - \frac{6}{T}\int_0^T \left(\partial_t P_t   \varphi\right)(x_0) dt\\ &=6n+\frac{6}{T}\big(\varphi(x_0)-P_T\varphi(x_0)\big)
 \leq6n,
\end{align*}
where the last inequality holds since $\varphi(x_0)=\min_X\varphi$.
For the second term, we use  
$P_t(\Delta_\varphi\psi)=\partial_t P_t\psi$ again and then integrate by parts, to
obtain
\begin{align*}
 \cP_T(\Delta_\varphi\psi)(x_0)
 &= \frac{6}{T} \int_0^1 s^2 \partial_s P_{(1+s)T/2} \psi ds =\frac{6}{T}P_T\psi(x_0)+\frac{12}{T}\int_0^1 sP_{(1+s)T/2}(-\psi)(x_0)\,ds\\
 &\leq \frac{12}{T}\int_0^1 s \left(P_{(1+s)T/2} (\psi^2)\right)^{1/2} ds = \frac{4\sqrt{3}}{T}\big(\cP_T(\psi^2)(x_0)\big)^{1/2} \\
& \leq\frac{4 \sqrt{3}}{T}  B_T(x_0)^{1/2}\,\mathcal{A}(\mu).
\end{align*}
Here we have used $\psi\leq0$, the Cauchy-Schwarz inequality in both space
and time, the bound \eqref{eq:duality}, and
$\|\psi\|_{L^{2n}(\mu)}\leq\mathcal{A}(\mu)$.
Since $\cP_T$ preserves order, we may apply it to \eqref{eq:trace} and
evaluate at $x_0$, which gives
\[
 n\,\cP_T h(x_0)
 \leq \cP_T(\tr_{\omegaphi}\omega)(x_0)+\cP_T(\Delta_\varphi\psi)(x_0)
 \leq 6n+\frac{4\sqrt{3}}{T} B_T(x_0)^{1/2}\,\mathcal{A}(\mu).
\]
This bound is uniform in $h$. Since $\sup_h\cP_T h(x_0)=B_T(x_0)$ by
\eqref{eq:average}, taking the supremum over $h$ and dividing by $n$ gives
\eqref{eq:closure}. Finally, if $nT\geq2\mathcal{A}(\mu)$, then
$B=B_T(x_0)$ satisfies $B\leq6+2\sqrt{3}B^{1/2}\leq12+B/2$, and hence $B\leq24$.
\end{proof}

\bigskip
\section{Proof of Theorem~\ref*{thm:main}}\label{sec:proof}

We can now complete the proofs of Theorem~\ref{thm:main} and
Corollary~\ref{cor:lp}. In both proofs, we assume that $f$ is smooth and
strictly positive.

\begin{proof}[Proof of Theorem~\ref{thm:main}]
By Yau's theorem~\cite{Yau}, the equation \eqref{eq:ma} has a smooth
solution, and its uniqueness in $L^\infty(X)\cap\PSH(X,\omega)$ follows
from the work of Dinew~\cite{Dinew}. It remains to prove the estimate. For
$nT=2\mathcal{A}(\mu)$, Corollary~\ref{cor:minimum} and
Lemma~\ref{lem:average} give
\[
 M\leq nT+B_T(x_0)\,\mathcal{A}(\mu)\leq nT+24\,\mathcal{A}(\mu)
\]
 and  we obtain the desired estimate.
\end{proof}

\begin{proof}[Proof of Corollary~\ref{cor:lp}]
We will fix $u\in\cH_\omega$, and set
$\beta=\alpha/p^*$ and $D=C_\alpha^{1/p^*}\|f\|_{L^p(X,\omega^n)}$.
Since $u\leq0$ and $\beta p^*=\alpha$, H\"older's inequality and
\eqref{eq:alpha} give
\[
 \int_X e^{\beta|u|}\,d\mu
 =\int_X e^{-\beta u}f\,\omega^n
 \leq\left(\int_X e^{-\alpha u}\omega^n\right)^{1/p^*}
             \|f\|_{L^p(X,\omega^n)}
 \leq D.
\]
In particular, $D\geq1$, since $\mu(X)=1$.

In order to obtain a logarithmic dependence on $\|f\|_{L^p}$, we set
$w=(\beta|u|-\log D)_+$. For $t>0$, Chebyshev's inequality gives
\[
 \mu\{w>t\}=\mu\{e^{\beta|u|}>De^t\}
 \leq \frac{1}{De^t}\int_X e^{\beta|u|}\,d\mu
 \leq e^{-t}.
\]
It follows from Fubini's theorem that
\begin{align*}
 \int_X w^{2n}\,d\mu
 &=\int_X\int_0^{w(x)}2nt^{2n-1}\,dt\,d\mu(x)\\
 &=2n\int_0^\infty t^{2n-1}\mu\{w>t\}\,dt\\
 &\leq 2n\int_0^\infty t^{2n-1}e^{-t}\,dt=(2n)!.
\end{align*}
Since $\beta|u|\leq\log D+w$, the triangle inequality gives
\[
 \beta\|u\|_{L^{2n}(\mu)}
 \leq\log D+\|w\|_{L^{2n}(\mu)}
 \leq\log D+\big((2n)!\big)^{1/(2n)}
 \leq\log D+2n.
\]
Substituting the values of $\beta$ and $D$, and taking the supremum
over $u\in\cH_\omega$, we obtain
\[
 \mathcal{A}(\mu)\leq\frac{1}{\alpha}
 \left(\log C_\alpha+p^*\log\|f\|_{L^p(X,\omega^n)}+2np^*\right).
\]
The estimate \eqref{eq:lp} now follows from Theorem~\ref{thm:main}.
\end{proof}

\begin{remark}
By a standard approximation argument, Theorem~\ref{thm:main} extends to
nonnegative densities $f\in L^p(X,\omega^n)$ with $p>1$ and, more generally,
to all probability densities with $\mathcal{A}(\mu)<\infty$
(see \cite{Kolodziej98}).
\end{remark}

\bigskip
\noindent{\bf Acknowledgements.} The authors would like to thank
Wangjian Jian for inspiring discussions.

\medskip
\noindent{\bf Declaration of AI use.} This work was carried out with substantial
assistance from AI (ChatGPT Astra 6.3).


\begin{thebibliography}{99}
\raggedright

\bibitem{BEGZ}
S.~Boucksom, P.~Eyssidieux, V.~Guedj and A.~Zeriahi,
\emph{Monge-Amp\`ere equations in big cohomology classes},
Acta Math. \textbf{205} (2010), 199--262.

\bibitem{DP}
J.-P.~Demailly and N.~Pali,
\emph{Degenerate complex Monge-Amp\`ere equations over compact K\"ahler manifolds},
Internat. J. Math. \textbf{21} (2010), no.~3, 357--405.

\bibitem{Dinew}
S.~Dinew, \emph{Uniqueness in $\mathcal E(X,\omega)$},
J. Funct. Anal. \textbf{256} (2009), no.~7, 2113--2122.

\bibitem{EGZ}
P.~Eyssidieux, V.~Guedj and A.~Zeriahi,
\emph{Singular K\"ahler-Einstein metrics},
J. Amer. Math. Soc. \textbf{22} (2009), no.~3, 607--639.


\bibitem{GPT}
B.~Guo, D.~H.~Phong and F.~Tong,
\emph{On $L^\infty$ estimates for complex Monge-Amp\`ere equations},
Ann. of Math. (2) \textbf{198} (2023), no.~1, 393--418.

\bibitem{GPSS}
B.~Guo, D.~H.~Phong, J.~Song and J.~Sturm,
\emph{Diameter estimates in K\"ahler geometry},
Comm. Pure Appl. Math. \textbf{77} (2024), no.~8, 3520--3556.

\bibitem{Jian-Song}
W.~Jian and J.~Song,
\emph{Type I estimates for the K\"ahler-Ricci flow I},
\href{https://arxiv.org/abs/2609.39620}{arXiv:2609.39620} (2026).

\bibitem{Kolodziej98}
S.~Ko\l odziej, \emph{The complex Monge-Amp\`ere equation},
Acta Math. \textbf{180} (1998), no.~1, 69--117.

\bibitem{Tian}
G.~Tian, \emph{On K\"ahler-Einstein metrics on certain K\"ahler
manifolds with $C_1(M)>0$}, Invent. Math. \textbf{89} (1987),
no.~2, 225--246.

\bibitem{Yau}
S.-T.~Yau, \emph{On the Ricci curvature of a compact K\"ahler manifold
and the complex Monge-Amp\`ere equation, I},
Comm. Pure Appl. Math. \textbf{31} (1978), 339--411.

\bibitem{Zhang}
Z.~Zhang, \emph{On degenerate Monge-Amp\`ere equations over closed K\"ahler manifolds},
Int. Math. Res. Not. (2006), Art. ID 63640.

\end{thebibliography}
\end{document}